\documentclass[11pt,reqno]{amsart}
\usepackage{amsmath}
\usepackage{cases}
\usepackage{mathrsfs}
\usepackage{bbm}
\usepackage{amssymb}
\usepackage{amscd}
\usepackage{amsfonts,latexsym,amsmath,
	amsthm,amsxtra,mathdots,amssymb,latexsym,mathabx}
\usepackage[all,cmtip]{xy}
\RequirePackage{amsmath} \RequirePackage{amssymb}
\usepackage{color}
\usepackage{colordvi}
\usepackage{multicol}
\usepackage{hyperref}
\usepackage{mathtools}
\usepackage[margin=1in]{geometry}
\usepackage{xcolor}

\hypersetup{
	colorlinks,
	linkcolor={red!50!black},
	citecolor={blue!100!black},
	urlcolor={blue!100!black}
}
\usepackage{cite}

\newcommand{\bea}{\begin{eqnarray}}
	\newcommand{\eea}{\end{eqnarray}}
\newcommand{\bna}{\begin{eqnarray*}}
	\newcommand{\ena}{\end{eqnarray*}}

\numberwithin{equation}{section}

\theoremstyle{plain}
\newtheorem{lemma}{Lemma}[section]
\newtheorem{theorem}[lemma]{Theorem}
\newtheorem{corollary}[lemma]{Corollary}

\theoremstyle{definition}

\newtheorem{remark}{Remark}

\renewcommand{\Re}{\operatorname{Re}}
\renewcommand{\Im}{\operatorname{Im}}

\newcommand{\R}{\mathbb{R}}
\newcommand{\Z}{\mathbb{Z}}
\newcommand{\dd}{\mathrm{d}}

\newcommand{\supp}{\operatorname{supp}}

\title[]
{On a non-linear exponential sum involving coefficients of logarithmic derivatives of automorphic $L$-functions}

\author{Na Zhao}
\address{School of Mathematics and Statistics, Shandong University, Weihai\\Weihai, Shandong 264209, China}
\email{nazhao@mail.sdu.edu.cn}



\begin{document}
	\begin{abstract}
		Let $\Lambda_\pi\left(n\right)$ be the Dirichlet coefficients of the negative logarithmic derivative of the standard $L$-function $L\left(s,\pi\right)$. For a class of cuspidal automorphic representations $\pi$ of $\mathrm{GL}_m(\mathbb A_{\mathbb Q})$ with $m\geq 2$, we establish nontrivial estimates for the exponential sum
			\[
		\sum_{N<n\leq 2N}\Lambda_\pi\left(n\right)e\left(\beta/n\right),
		\]
		in ranges of $\beta$ depending on $m$. For the classical von Mangoldt function, our estimate extends the range obtained by Karthick Babu and Sankaranarayanan. As an application, for sufficiently large $x$ and $0\leq h\leq x$, the number of integers in $(x,x+h]$ with largest prime factor in $(x^{2/3},2x^{2/3}]$ is $h\sum_{x^{2/3}<p\leq 2x^{2/3}}p^{-1}+O\left(x^{5/9}\left(\log x\right)^3\right)$.
	\end{abstract}
	\maketitle
	
	\section{Introduction}\label{introduction}
	Problems concerning the distribution of arithmetic function twisted some exponential function over primes are very classical in analytic number theory.
	We consider the cancellation of arithmetic coefficients against a reciprocal phase. Let $a$ be an arithmetic function. We establish estimates for the sum 
	\begin{equation}\label{eq:weighted-sum}
		S_a\left(N,N';\beta\right)=\sum_{N<n\leq N'}\Lambda(n)a(n)e\left(\beta/n\right),
	\end{equation}
	where $e(x)\coloneq\exp\left(2\pi i x\right)$ and $\Lambda$ is the von Mangoldt function, $N\geq 3$, $N<N'\leq 2N$ and $\beta\in\mathbb R$.
	
	When $a$ is the constant function $a(n)=1$, sums of the form \eqref{eq:weighted-sum} arise in the work of Granville and Ramar\'e on squarefree binomial coefficients \cite[Theorem~9 and Corollary~2]{GR1996}. Karthick Babu and Sankaranarayanan used Vaughan's identity and exponent pair to prove
	\begin{equation}\label{eq:bs}
		S_{1}\left(N,N';\beta\right
		)\ll \bigl(\beta^{2/9}N^{11/18}+\beta^{-1/2}N^{3/2}\bigr)\left(\log N\right)^4
	\end{equation}
	for sufficiently large $\beta>0$ and
	\[
	c_1\beta^{4/7}(\log\beta)^{90/7}
	\leq N\leq c_2\beta/(\log\beta)^{10},
	\]
	with absolute positive constants $c_1$ and $c_2$ \cite[Theorem~1]{BS}.

	 In this paper, we are able to improve Karthick Babu and Sankaranarayanan's result \eqref{eq:bs}. We state the result as follow.
	\begin{theorem}\label{thm:classical}
	For any $N < N' \le 2N$ and $N\leq \beta\leq N^2$,
	\begin{align*}
 		S_{1}(N,N';\beta)  \ll \left( \beta^{1/2} + N^{5/6} + \beta^{-1/2} N^{3/2} \right) \left(\log N\right)^{3}.
	\end{align*}
	 For absolute constants $c_1, c_2>0$, the bound is $O_{c_1,c_2}\left(N/\log N\right)$ throughout $ c_1\beta^{1/2}\left(\log N\right)^{4}\leq N \leq c_2\beta/\left(\log\beta\right)^{8}$.
	\end{theorem}	
	
	We next take $a$ from a cuspidal automorphic representation. Let $\mathbb A_{\mathbb Q}$ denote the adele ring of $\mathbb Q$. For $m=2$, let $\pi$ be a fixed irreducible unitary cuspidal automorphic representation of $\mathrm{GL}_m(\mathbb A_{\mathbb Q})$. We take the representation attached to a normalized holomorphic Hecke cusp form of even weight or a weight-zero Hecke--Maass cusp form $g$, for $\mathrm{SL}_2(\mathbb Z)$. For $m\geq 3$, let $\pi$ be a fixed irreducible unitary
	cuspidal automorphic representation of
	$\mathrm{GL}_m(\mathbb A_{\mathbb Q})$
	with trivial central character, which is unramified
	at every finite place and spherical at the
	archimedean place.
	
	For $s$ in a right half-plane of absolute convergence, the standard $L$-function of $\pi$ is
	\[
	L(s,\pi)=\sum_{n\geq 1}\frac{\lambda_\pi(n)}{n^s}
	=\prod_p\prod_{j=1}^m
	\bigl(1-\alpha_{\pi,j}(p)p^{-s}\bigr)^{-1}.
	\]
	Here, $\alpha_{\pi,j}(p)$ are the Satake parameters at $p$, and $\lambda_\pi(n)$ are the standard Dirichlet coefficients with $\lambda_\pi(1)=1$. Logarithmic derivative gives
	\begin{align}
	-\frac{L'(s,\pi)}{L(s,\pi)}
	=\sum_{n\geq 1}\frac{\Lambda_\pi(n)}{n^s},
	\qquad
	\Lambda_\pi(n)=\Lambda(n)a_\pi(n)\label{eq:define of Lambda pi},
	\end{align}
	where
	\[
	a_\pi(n)=
	\begin{cases}
		\displaystyle\sum_{j=1}^m\alpha_{\pi,j}(p)^k,
		&n=p^k,\ k\geq 1, \\
		0,&\text{otherwise}.
	\end{cases}
	\]
	
	Jiang and L\"u \cite[(1.9) and Theorem~1]{JL} study, for a Hecke--Maass cusp form $F$ for $\mathrm{SL}_m(\mathbb Z)$, the sum
	\[
	\sum_{n\leq N}
	\Lambda(n)A_F(n,1,\ldots,1)e(\alpha n^\theta),
	\qquad \alpha>0,\quad 0<\theta<1.
	\]
	Here $A_F(n_1,\ldots,n_{m-1})$ denotes a Fourier--Whittaker coefficient, with $A_F(1,\ldots,1)=1$. Their proof compares this sum with the one weighted by $\Lambda_F(n)$, the coefficients of the logarithmic derivative of the standard $L$-function of $F$. The two weights agree at primes and differ only at higher prime powers \cite[(3.1)]{JL}.  
	
	For the representation $\pi$ fixed above, we work directly with $\Lambda_\pi(n)$ against the reciprocal phase. Thus our sum is
	\[
	S_\pi(N;\beta)=\sum_{N<n\leq 2N}\Lambda_\pi(n)e\left(\beta/n\right).
	\]

	For $m\geq 3$, since $\pi_\infty$ is spherical
	and $\pi$ has trivial central character, its
	archimedean factor can be written as
	\begin{equation}
		\gamma_\pi(s)
		=\pi^{-ms/2}
		\prod_{j=1}^{m}
		\Gamma\left(\frac{s-\mu_{\pi,j}}{2}\right),
		\qquad
		\sum_{j=1}^{m}\mu_{\pi,j}=0\label{eq: archimedean factor}.
	\end{equation}
	Here $\mu_{\pi,j}$ are the archimedean Langlands
	parameters. Since $\pi$ is unitary, the archimedean Langlands parameters
	of its contragredient $\widetilde{\pi}$ satisfy $	\{\mu_{\widetilde{\pi},j}\}_{j=1}^{m}
	=
	\{\overline{\mu}_{\pi,j}\}_{j=1}^{m}$.
	Moreover, by the Luo--Rudnick--Sarnak \cite[Theorem1.2]{LRS} bound,
	\begin{align}
	|\Re\mu_{\pi,j}|
	\leq \frac12-\frac{1}{m^2+1},
	\qquad 1\leq j\leq m\label{eq: LRS bound}.
	\end{align}
	
	 For $S_\pi\left(N;\beta\right)$, our results are as following.
	\begin{theorem}[Degree two]\label{thm:two}
		Let $\pi$ belong to the degree-two class above. For $0<\bigl|\beta\bigr|\leq N^{5/3}$, one has
		\begin{align*}
		S_\pi(N;\beta)\ll_{\pi} |\beta|N^{-2/3}\log N+\left(N^{5/6}+|\beta|^{-1/2}N^{3/2}\right) \left(\log N\right)^{3},
		\end{align*}
		For fixed $c_1,c_2>0$, the bound is $O_{\pi,c_1,c_2}\left(N/\log N\right)$ throughout $c_1N\left(\log N\right)^{8}\leq |\beta|\leq c_2N^{5/3}/\left(\log N\right)^2$.
	\end{theorem}
	
	\begin{theorem}[Higher degree]\label{thm:higher}
		Let $\pi$ belong to the full-level spherical class specified above, with gamma factor \eqref{eq: archimedean factor}. Fix $c_1,c_2>0$. For $m=3,4$ we have \begin{align*}
		S_\pi(N;\beta)
			\ll_{m,\pi}
			N^{-m/2+1/3}\bigl|\beta\bigr|^{m/2}\log N+\left(N^{5/6}+  \bigl|\beta\bigr|^{-1/2}N^{3/2}\right)\left(\log N\right)^{3},
		\end{align*}
		 uniformly for $c_1N\left(\log N\right)^{8}\leq \bigl|\beta\bigr|\leq c_2N^{1+4/(3m)}/(\log N)^{4/m}$. 
		 
		 For $m\geq 5$ we have
		\begin{align*}
			S_\pi(N;\beta)
			\ll_{m,\pi} N^{-m/2+2/(m+2)}|\beta|^{m/2}\log N
			+\bigl(N^{(m+1)/(m+2)}+|\beta|^{-1/2}N^{3/2}\bigr)\left(\log N\right)^{3},
		\end{align*}
		 uniformly for $c_1N\left(\log N\right)^{8}\leq |\beta|
		\leq c_2N^{1+2/(m+2)}/(\log N)^{4/m}$.
		
		In both ranges, $S_\pi(N;\beta)\ll_{m,\pi,c_1,c_2}N/\log N$.
	
	\end{theorem}
	We apply Theorem$\,$\ref{thm:classical} to a short-interval counting problem.
	For an integer $n\ge2$, let $P^+(n)=\max\{p:p\mid n\}$, and put $P^+(1)=1$.
	For real $x>8$ and $0\le h\le x$, define
	\[
	\mathcal A(x,h)
	=\#\{n\in\mathbb{N}:x<n\le x+h,\ x^{2/3}<P^+(n)\le2x^{2/3}\},
	\]
	where $\#E$ is the cardinality of a finite set $E$.
	\begin{corollary}\label{cor:application}
		There is an absolute $x_0>8$ such that, uniformly for real $x\ge x_0$ and $0\le h\le x$,
		\begin{equation}\label{eq:application}
			\mathcal A(x,h)
			=h\sum_{x^{2/3}<p\le2x^{2/3}}\frac1p
			+O\!\left(x^{5/9}\left(\log x\right)^{3}\right).
		\end{equation}
		The implied constant is absolute.
		For every fixed $0<\varepsilon<4/9$, it follows uniformly for
		$x^{5/9+\varepsilon}\le h\le x$ that
		\begin{equation}\label{eq:application-asymptotic}
			\mathcal A(x,h)
			=\left(\frac{3\log2}{2}+o(1)\right)\frac h{\log x}
			\qquad(x\to\infty).
		\end{equation}
	\end{corollary}
	The reciprocal sawtooth estimates of Liu, Wu and Yang \cite[Proposition~4.1, (4.3)]{LWY}, in the prime-sum form of Ma and Wu \cite[(2.5)--(2.6)]{MW}, give an error of $O_\delta(x^{5/9+\delta}/\log x)$ for any fixed $\delta>0$. Taking $\delta=\varepsilon/2$ already gives \eqref{eq:application-asymptotic} by the prime number theorem and partial summation.
	\subsection*{notation}
	 The notations $A\ll B$ and $A=O(B)$ mean $|A|\leq C B$ for a constant $C>0$. And the notation $f\left(x\right)=o(1),\,\left(x\to x_0\right)$ denotes $\lim_{x\to x_0} f\left(x\right)=0$. $\varepsilon$ is an arbitrarily small positive number.
	\section{Preliminaries}\label{prelim}
	For the fixed representations in Section~\ref{introduction}, in a sufficiently far right half-plane of absolute convergence, one has
	\begin{equation}\label{eq:coeff-def}
		L(s,\pi)^{-1}=\sum_{n\ge1}\frac{\mu_\pi(n)}{n^s},\quad
		-\frac{L'}{L}(s,\pi)=\sum_{n\ge1}\frac{\Lambda_\pi(n)}{n^s}.
	\end{equation}
	Write
	\[
	L(s,\pi\times\tilde{\pi})=\sum_{n\ge1}\frac{\lambda_{\pi\times\tilde{\pi}}(n)}{n^{s}},\qquad
	-\frac{L'}{L}(s,\pi\times\tilde{\pi})=\sum_{n\ge1}\frac{\Lambda_{\pi\times\tilde{\pi}}(n)}{n^{s}}.
	\]
	The first sequence is multiplicative. The second is supported on prime powers. Unitarity gives
	$\{\alpha_{\tilde{\pi},j}(p)\}_j=\{\overline{\alpha_{\pi,j}(p)}\}_j$.
	
	\begin{lemma}\label{lem:majorant}
		For every $n\ge1$, we have
		\begin{equation}\label{eq:majorants}
			\lambda_{\pi\times\tilde{\pi}}(n)\ge0,\qquad
			|\lambda_\pi(n)|^2\le \lambda_{\pi\times\tilde{\pi}}(n),\qquad |\mu_\pi(n)|^2\le \lambda_{\pi\times\tilde{\pi}}(n).
		\end{equation}
		For the Dirichlet convolution, one has
		\begin{equation}\label{eq:RSconv}
			\Lambda_{\pi\times\tilde{\pi}}(n)=\Lambda(n)|a_\pi(n)|^2,
			\quad \lambda_{\pi\times\tilde{\pi}}*\Lambda_{\pi\times\tilde{\pi}}(n)=\lambda_{\pi\times\tilde{\pi}}(n)\log n,\quad \mu_\pi*\Lambda_{\pi}(n)=-\mu_\pi\log n
		\end{equation}
		and
		\begin{equation}\label{eq:RSmean}
			\sum_{n\le x}\lambda_{\pi\times\tilde{\pi}}(n)\ll_\pi x\qquad(x\ge1).
		\end{equation}
	\end{lemma}
	
	\begin{proof}
		Rudnick and Sarnak \cite{RS} give the result $	\lambda_{\pi\times\tilde{\pi}}(n)\ge0$. The other equations in \eqref{eq:majorants} can be found in \cite[Lemma 4.6]{JL2021}.
		We now turn to the logarithmic-derivative coefficients.
		Taking the negative logarithmic derivative of the local factor gives
		\[
		\begin{aligned}
			-\frac{L_p'}{L_p}(s,\pi\times\widetilde\pi)
			&=
			\sum_{k\ge1}
			(\log p)
			\sum_{i,j=1}^m
			\left(\alpha_{\pi,i}\overline{\alpha_{\pi,j}}\right)^k
			p^{-ks}.
		\end{aligned}
		\]
		Then one obtains
		\[
		\begin{aligned}
			\Lambda_{\pi\times\widetilde\pi}(p^k)=
			(\log p)
			\left|
			\sum_{j=1}^m\alpha_{\pi,j}(p)^k
			\right|^2,\quad a_\pi(p^k)=\sum_{j=1}^m\alpha_{\pi,j}(p)^k.
		\end{aligned}
		\]
		This becomes $	\Lambda_{\pi\times\widetilde\pi}(n)
		=
		\Lambda(n)|a_\pi(n)|^2$.
	
		To prove the convolution identity, use
		\begin{align*}
			L(s,\pi\times\widetilde\pi)
			\left(
			-\frac{L'}{L}(s,\pi\times\widetilde\pi)
			\right)
			=
			\left(
			\sum_{n\ge1}\frac{\lambda_{\pi\times\tilde{\pi}}(n)}{n^{s}}
			\right)
			\left(
			\sum_{n\ge1}
			\frac{\Lambda_{\pi\times\widetilde\pi}(n)}{n^{s}}
			\right)
			=
			\sum_{n\ge1}
			\frac{\bigl(
			\lambda_{\pi\times\tilde{\pi}}*\Lambda_{\pi\times\widetilde\pi}
			\bigr)(n)}{n^{s}}.
		\end{align*}
		Comparing Dirichlet coefficients yields $	\lambda_{\pi\times\tilde{\pi}}*\Lambda_{\pi\times\widetilde\pi}(n)
		=
		\lambda_{\pi\times\tilde{\pi}}(n)\log n$.
	
		Similarily,
		\begin{align*}
			\left(L^{-1}\left(s,\pi\right)\right)'=-\frac{L'}{L}\left(s,\pi\right)L^{-1}\left(s,\pi\right),
		\end{align*}
		comparing Dirichlet coefficients yields $\mu_\pi*\Lambda_{\pi}
		=-\mu_\pi\log n$.
		For \(\lambda_{\pi\times\tilde{\pi}}(n)\ge0\), the standard Rankin--Selberg summatory
		estimate gives
		\[
		\sum_{n\le x}\lambda_{\pi\times\tilde{\pi}}(n)\ll_\pi x
		\qquad (x\ge1),
		\]
		This is the formula in the proof of Rudnick--Sarnak~\cite[Proposition~5.1]{RS}.
	\end{proof}
	
	\begin{lemma}\label{lem:truncation}
		Let $c:\mathbb{N}\to\mathbb{C}$ satisfy $|c(n)|^2\le \lambda_{\pi\times\tilde{\pi}}(n)$. For each $n$, choose an arbitrary subset $ D_n$ of its positive divisors and put
		$g(n)=\sum_{d\in D_n}c(n/d)\Lambda_\pi(d)$.
		Then
		\begin{equation}\label{eq:truncation}
			|g(n)|^2\le \lambda_{\pi\times\tilde{\pi}}(n)(\log n)^2,
			\qquad \sum_{n\le x}|g(n)|^2\ll_\pi x(\log x)^2.
		\end{equation}
		The constant is independent of the sets $ D_n$.
	\end{lemma}
	\begin{proof}
		For $n=1$ or $ D_n=\varnothing$ the assertion holds with $g(n)=0$.
		For $n\ge2$, by using Cauchy--Schwarz together with \eqref{eq:define of Lambda pi}, we have
		\begin{align*}
			|g(n)|^2
			&\le\left(\sum_{d\in D_n}\Lambda(d)\right)
			\left(\sum_{d\in D_n}|c(n/d)|^2\Lambda(d)|a_\pi(d)|^2\right)\\
			&\le(\log n)\sum_{d\mid n}\lambda_{\pi\times\tilde{\pi}}(n/d)\Lambda_{\pi\times\tilde{\pi}}(d)\\
			&=(\log n)(\lambda_{\pi\times\tilde{\pi}}*\Lambda_{\pi\times\tilde{\pi}})(n)
			=\lambda_{\pi\times\tilde{\pi}}(n)(\log n)^2.
		\end{align*}
	 Summing and applying \eqref{eq:RSmean} proves the second estimate.
	\end{proof}
	In particular, for real $U\ge1$, define
	\begin{equation}\label{eq:truncated-gammas}
		\gamma_{3,U}(v)=\sum_{\substack{bc=v\\b,c\le U}}\mu_\pi(b)\Lambda_\pi(c),
		\qquad
		\gamma_{4,U}(v)=\sum_{\substack{ac=v\\c>U}}\lambda_\pi(a)\Lambda_\pi(c).
	\end{equation}
	By Lemmas~\ref{lem:majorant}--\ref{lem:truncation},
	\begin{equation}\label{eq:gamma-norms}
		\sum_{V<v\le2V}|\gamma_{j,U}(v)|^2\ll_\pi V\log^2 V
		\quad(j=3,4),
		\qquad
		\sum_{n\le x}\left(|\lambda_\pi(n)|^2+|\mu_\pi(n)|^2\right)\ll_\pi x.
	\end{equation}
	\begin{lemma}\label{1lemma}
		For $N < n \leq 2N$, $n \geq N^\eta$ with $\eta \leq 1/3$, we have
		\begin{align*}
			\Lambda_{\pi}\left(n\right) &= \Lambda_{1,\pi}\left(n\right) + \Lambda_{2,\pi}\left(n\right) + \Lambda_{3,\pi}\left(n\right) + \Lambda_{4,\pi}\left(n\right),
		\end{align*}
		where
		\begin{align}
		\Lambda_{1,\pi}\left(n\right) &= \sum_{\substack{ab=n \\ b \leqslant N^\eta}} \mu_\pi\left(b\right) \lambda_\pi\left(a\right) \log a,\\
		\Lambda_{2,\pi}\left(n\right) &= - \sum_{\substack{abc=n \\ bc \leqslant N^\eta}} \mu_\pi\left(b\right) \Lambda_\pi\left(c\right) \lambda_\pi\left(a\right),\label{eq:V2}\\
		\Lambda_{3,\pi}\left(n\right) &= - \sum_{\substack{abc=n \\  b,c \leqslant N^\eta\\bc>N^{\eta}}} \mu_\pi\left(b\right) \Lambda_\pi\left(c\right) \lambda_\pi\left(a\right),\label{eq:V3}\\
		\Lambda_{4,\pi}\left(n\right) &= \sum_{\substack{abc=n \\ b,c > N^\eta}} \mu_\pi\left(b\right) \Lambda_\pi\left(c\right) \lambda_\pi\left(a\right)\label{eq:V4}.
		\end{align}
	\end{lemma}
	\begin{proof}
	\begin{align*}
		\frac{L'}{L}(s,\pi)
		&=
		L'(s,\pi)M(s)
		+
		L(s,\pi)M(s)N(s)\\
		&\quad+
		\left(
		\frac{L'}{L}(s,\pi)+N(s)
		\right)
		\left(
		1-L(s,\pi)M(s)
		\right)
		-
		N(s),
	\end{align*}
	where $	M(s)=\sum_{n\le U}\mu_\pi(n)n^{-s}$ and $	N(s)=\sum_{n\le V}\Lambda_\pi(n)n^{-s}$.
     Thus
     \begin{align}
     	\Lambda_\pi(n)
     	&=
     	\sum_{\substack{ab=n\\ b\le U}}
     	\mu_\pi(b)
     	\lambda_\pi\left(a\right)
     	\log a
     	-
     	\sum_{\substack{abc= n\\ b\le U,\;c\le V}}
     	\mu_\pi(b)\Lambda_\pi(c)
     	\lambda_\pi\left(a\right)
     	+
     	\sum_{\substack{abc= n\\ b>U,\;c>V}}
     	\mu_\pi(b)\Lambda_\pi(c)
     	\lambda_\pi\left(a\right).
     \end{align}
		Let $U=V=N^\eta$, $n>N\ge U$ the first term vanishes. The second convolution splits into $bc\le U$ and $bc>U$. And for $U=V=N^\eta$ the length are $N^{1-2\eta}<a<2N^{1-\eta}$ in \eqref{eq:V3} and $N^{\eta}<b<2N^{1-\eta}$ in \eqref{eq:V4}. Here, $S_{j,\pi}=\sum_{n}\Lambda_{j,\pi}(n)e\left(\beta/n\right)$, $j=3,4$ is Type II sum. For $j=1,2$, $S_{j,\pi}$ denotes Type I sum.
	\end{proof}
	\begin{lemma}\label{4lemma}
		Let $U(x)$ be real functions in $[a,b]$. If $U''(x) \geq v > 0$ or $U''(x) \leq -v < 0$, then
		\begin{align*}
			\int_a^b e\left(U(x)\right)\,\dd x \ll \frac{1}{\sqrt{v}}.
		\end{align*}
	\end{lemma}
	\begin{proof}
		See \cite[Lemma 4.4]{9}.
	\end{proof}
	
	We need the following result to estimate certain bilinear forms with exponentials.
	\begin{lemma}\label{5lemma}
		Let $h(x)$, $g(x)$ be real-valued functions on $[U, 2U]$, $[V, 2V]$ respectively, such that $h \ll H$,  $g \ll G$ and $|h'| \geq HU^{-1}$, $|g'| \geq GV^{-1}$. Then for any complex number $\xi_u$,  $\gamma_v$ we have
		\begin{align*}
			\sum_u \sum_v \xi_u \gamma_v e\left(h(u)g(v)\right) \ll \left(HG\right)^{-\frac{1}{2}}\left(HG+U\right)^{\frac{1}{2}}\left(HG+V\right)^{\frac{1}{2}}\|\xi\|\|\gamma\|,
		\end{align*}
		where $\|\xi\|^2=\sum |\xi_u|^2$ and $\|\gamma\|^2=\sum |\gamma_v|^2$.
	\end{lemma}
	\begin{proof}
		The proof can be found in \cite[Theorem 1]{IK}.
	\end{proof}
	
	\section{Proof of Theorem \ref{thm:classical}}
	\begin{lemma}\label{3eq: treatment of the Type II sums}
		In the treatment of the Type II sums, after a dyadic
		decomposition we encounter sums of the form
		\[
		S
		=\mathop{\sum\sum}_{\substack{U<u\leq 2U, V<v\leq 2V\\ N<uv\leq N_1}}
		\xi(u)\gamma(v)
		e\!\left(\frac{\beta}{uv}\right),
		\qquad
		N< N_1\leq 2N.
		\]
		We only need to consider that
		\begin{align*}
			S
			\ll
			\left(
			|\beta|^{1/2}N^{-1/2}
			+U^{1/2}
			+V^{1/2}
			+|\beta|^{-1/2}N
			\right)
			\|\xi\|\|\gamma\|\log N+
			N^{-5/2}
			\|\xi\|\|\gamma\|.
		\end{align*}
	\end{lemma}
	\begin{proof}
	We first remove the product restriction $N<uv\leq N_1$
		by a truncated Perron formula. Write $[t]=\max\{n\in\Z:n\leq t\}$ and $\{t\}=t-[t]$. Put
		\[
		z_0=[N]+\frac{1}{2},
		\qquad
		z_1=[N_1]+\frac12,
		\qquad
		\sigma=\frac{1}{\log N},
		\qquad
		T=N^4.
		\]
		Since $q=uv$ is an integer, then $	1_{N<q\leq N_1}
		=
		1_{q<z_1}-1_{q<z_0}$.
		Taking \(y=q/z_j\), \(j=0,1\), we use the truncated Perron formula
		\begin{align}
		1_{0<y<1}
		=
		\frac{1}{2\pi i}
		\int_{\sigma-iT}^{\sigma+iT}
		z_j^s q^{-s}\frac{\dd s}{s}
		+
		O\!\left(
		\frac{(q/z_j)^{-\sigma}}
		{\max\{1,T|\log(q/z_j)|\}}
		\right),\quad y>0,\,\, y\neq 1\label{eq:truncated Perron formula}.
		\end{align}
		 Since \(q\) is an integer and \(z_j\) is a
		half-integer, we have $|q-z_j|\geq 1/2$.
		One obtains,
		\[
		\left|\log\left(q/z_j\right)\right|=\bigl|\log q-\log z_j\bigr|=\left|1/t\left(q-z_{j}\right)\right|
		\gg
		\frac{|q-z_j|}{\max(q,z_j)}
		\gg N^{-1}.
		\]
		Thus the $O$-term in \eqref{eq:truncated Perron formula} becomes $O\left(N/T\right)$.
		It follows that
		\begin{align}
			S
			&=
			\frac{1}{2\pi i}
			\int_{\sigma-iT}^{\sigma+iT}
			\frac{z_1^s-z_0^s}{s}
			\sum_{U<u\leq 2U}
			\sum_{V<v\leq 2V}
			\xi(u)u^{-s}
			\gamma(v)v^{-s}
			e\!\left(\frac{\beta}{uv}\right)
			\,\dd s\nonumber\\
			&\quad
			+
			O\!\left(
			\frac{N}{T}
			\sum_{U<u\leq 2U}|\xi(u)|
			\sum_{V<v\leq 2V}|\gamma(v)|
			\right)\label{eq:perron-separation}.
		\end{align}
		By the Cauchy--Schwarz inequality, together with $T=N^4$, the error term becomes $O\left(	N^{-3}(UV)^{1/2}
		\|\xi\|\|\gamma\|\right)$.

		For $s=\sigma+it$, with $\sigma>0$
		\[
		\sum_{U<u\leq 2U}\bigl|\xi(u)u^{-s}\bigr|^2\ll \|\xi\|^2,
		\qquad
		\sum_{V<v\leq 2V}\bigl|\gamma(v)v^{-s}\bigr|^2\ll \|\gamma\|^2.
		\]
		Taking $\sigma=1/\log N$, we have $z_j^\sigma\ll 1$ and
		\[
		\int_{-T}^{T}
		\frac{dt}{|\sigma+it|}
		\ll
		\log T+\frac1{\sigma}
		\ll \log N.
		\]
		Let $h(u)=\beta/u$, $g(v)=1/v$. Thus by Lemma \ref{5lemma} and \eqref{eq:perron-separation}, one has
		\begin{align*}
			S
			\ll
			\left(
			|\beta|^{1/2}N^{-1/2}
			+U^{1/2}
			+V^{1/2}
			+|\beta|^{-1/2}N
			\right)
			\|\xi\|\|\gamma\|\log N+
			N^{-5/2}
			\|\xi\|\|\gamma\|.
		\end{align*}
	\end{proof}
	\subsection{proof of Theorem \ref{thm:classical}}
	 For $1\le j\leq 4$, define $\Lambda_j(n)$ by replacing
	$\left(\lambda_\pi,\mu_\pi,\Lambda_\pi\right)$ with $\left(1,\mu,\Lambda\right)$
	in Lemma \ref{1lemma}, respectively, without changing any summation condition.
	For $S_{3}$ and $S_4$, one needs to estimate the following sum
	\begin{align*}
	S_{\text{dyadic}}=\mathop{\sum\sum}_{\substack{U<u\leq 2U,V<v\leq 2V\\N<uv\leq N'}}\xi(u)\gamma(v)e\left(\frac{\beta}{uv}\right),
	\end{align*}
	where $\xi\left(u\right)$ is
	\begin{align*}
		\sum_{\substack{u=ct\\c,t\leq N^{\eta}}}\mu(c)\Lambda(t) \text{ and } \sum_{\substack{u=dt\\t>N^{\eta}}}\Lambda(t),
	\end{align*}
	and $\gamma\left(v\right)$ is	$1 \text{ and } \mu\left(v\right)$ for $S_{3}$ and $S_4$, respectively. Here, $N^{\eta}\ll U\ll N^{2\eta}$, $N^{1-2\eta}\ll V\ll N^{1-\eta}$, $UV\asymp N$ for $S_{3}$, $N^{\eta}\ll U\ll N^{1-\eta}$, $N^{\eta}\ll V\ll N^{1-\eta}$, $UV\asymp N$ for $S_4$. 	The following estimate is needed
	\begin{align}
		\sum_{U<u\leq 2U}\bigl|\xi\left(u\right)\bigr|^2\ll \sum_{U<u\leq 2U}\bigl|\sum_{u = ct} \Lambda(t)\bigr|^2\ll U\log^2 U,\quad 	\sum_{V<v\leq 2V}\bigl|\gamma\left(v\right)\bigr|^2&\ll V\label{3eq: estimate of norm xi and gamma}.
	\end{align}
	 By using Lemma \ref{3eq: treatment of the Type II sums} and \eqref{3eq: estimate of norm xi and gamma}, one obtains
	\begin{align}
		S_{\text{dyadic}}
		\ll&
		\log N
		\left(
		|\beta|^{1/2}N^{-1/2}
		+U^{1/2}
		+V^{1/2}
		+|\beta|^{-1/2}N
		\right)
		\left(UV\right)^{1/2}\log U
		\nonumber\\
		&\quad+
		N^{-5/2}
		\left(UV\right)^{1/2}\log U.
	\end{align}
	Since $UV\asymp N$, there are $O\left(\log N\right)$ many dyadic intervals. Thus summing up all the dyadic intervals, we have
		\begin{align*}
			S_{3}+S_{4}\ll&
			\left(
			|\beta|^{1/2}
			+N^{1-\eta/2}
			+|\beta|^{-1/2}N^{3/2}
			\right)
			\log^3 N.
		\end{align*}
       Then for $S_{2}$, we define
       \begin{align*}
	   \xi\left(u\right)=\sum_{u=ct}\mu\left(c\right)\Lambda\left(t\right).
      \end{align*}
       For any exponent pair $\left(k,l\right)\neq\left(0,1\right)$, by appplying partial summation, one obtains
     \begin{align*}
 	 S_{2} &= 	-\sum_{u\leq   N^{\eta}}\xi\left(u\right)\sum_{N/u<v\leq N'/u}e\left(\frac{\beta}{uv}\right)\\
  	&\ll \sum_{u \leq N^\eta}     \bigl|\xi(u)\bigr| \left( |\beta|^k N^{l-2k} u^{k-l} + |\beta|^{-1} N^2 u^{-1} \right) \\
 	&\ll  |\beta|^k N^{ l - 2k       +\left(1+k-l\right) \eta} \log N + |\beta|^{-1} N^2 \log^{2} N .
     \end{align*}
	
		For any exponent pair $\left(k,l\right)\neq\left(0,1\right)$, $S_1$ becomes that
		\begin{align*}
			S_{1}&=\sum_{b\leq N^{\eta}}\mu\left(b\right)\sum_{N/b<a\leq N'/b}e\left(\frac{\beta}{ab}\right)\log a\\
	       &\ll |\beta|^k N^{ l - 2k +\left(1+k-l\right) \eta}\log N+|\beta|^{-1}N^{2}\log^{2} N.
		\end{align*}
	    For $|\beta|\geq N$,   $|\beta|^{-1}N^2\leq |\beta|^{-1/2}N^{3/2}$ is obvious. Summing up all the terms, we have
		\begin{align*}
				S_{1}(N,N';\beta) \ll |\beta|^k N^{ l - 2k +\left(1+k-l\right) \eta}\log N+ \left( |\beta|^{1/2} + N^{1-\eta/2} + |\beta|^{-1/2} N^{3/2} \right) \log^{3} N.
		\end{align*}
		Choosing $\eta=1/3$, and taking exponent pair $(k,l) = (1/6, 2/3)$ one obtains
		\begin{align*}
				S_{1}(N,N';\beta)&\ll |\beta|^{1/6} N^{1/2} \log N  + \left( |\beta|^{1/2} + N^{5/6} + |\beta|^{-1/2} N^{3/2} \right) \log^{3} N .
		\end{align*}
		For $|\beta|\leq N^2$, $|\beta|^{1/6} N^{1/2}\leq N^{5/6}$. Thus for $N\leq |\beta|\leq N^2$, one has
		\begin{align*}
				S_{1}(N,N';\beta)&\ll \left( |\beta|^{1/2} + N^{5/6} + |\beta|^{-1/2} N^{3/2} \right) \log^{3} N .
		\end{align*}
		
		Now, we need the nontrivial estimate $	S_{1}(N,N';\beta)=o\left(N\right)$. This means that, for sufficiently large $\beta>N>0$, one obtains
		\begin{align*}
			\beta^{-1/2} N^{3/2}\log^{3} N\ll N/\log N\quad\text{ i.e. }\quad N\ll \beta/\left(\log \beta\right)^{8},
		\end{align*}
		We also need that
		\begin{align*}
			\beta^{1/2} \log^{3} N\ll N/\log N\quad\text{ i.e. }\quad N\gg  \beta^{1/2}\left(\log \beta\right)^{4}.
		\end{align*}
		Thus  $S_{1}(N,N';\beta)=O_{c_1,c_2}\left(N/\log N\right)$
		holds for $N$ satisfying $ c_1\beta^{1/2}\left(\log \beta\right)^{4}\leq N \leq c_2 \beta/\left(\log \beta\right)^{8}$. 
	This completes the proof of Theorem \ref{thm:classical}.
	\begin{remark}
		Let $\beta=N^a$ with $a$ fixed. The two upper-bound exponents are
		\begin{align*}
		E_{\mathrm{new}}(a)=\max\{a/2,5/6,3/2-a/2\},\qquad
		E_{\mathrm{BS}}(a)=\max\{2a/9+11/18,3/2-a/2\}.
		\end{align*}
		The strict power improvement over the Babu--Sankaranarayanan bound is on $16/13<a<7/4$. 
	\end{remark}
	\section{voronoi' formula}
	 We write $C_c^\infty\left(\left(0,\infty\right)\right)$ for smooth compactly supported functions on the positive real axis, their support is bounded away from zero.
	\subsection{case degree $m\geq 3$}
	Let $\pi$ belong to the full-level spherica class defined as section$\,$\ref{introduction}. $\psi\in C_c^\infty\left(\left(0,\infty\right)\right)$ is a smooth function with $|\psi\bigr|\leq 1$, then
	\begin{align*}
		\sum_{n\ge1}\lambda_\pi(n)\psi(n)=
		\sum_{n\ge1}
		\frac{\lambda_{\widetilde{\pi}}(n)}{n}
	\Psi\left(n\right),
	\end{align*}
	where
	\begin{align}
	\Psi\left(n\right)=
		\frac{\varepsilon_\pi}{2\pi i}
		\int_{(-c)}
		\tilde{\psi}(s)
		\frac{\gamma_{\widetilde{\pi}}(1-s)}
		{\gamma_\pi(s)}
		n^s\,\dd s,\quad |\varepsilon_\pi|=1\label{eq: voronoi for higher degree}.
	\end{align}
	\begin{proof}
		Let $\psi\in C_c^\infty\left(\left(0,\infty\right)\right)$. Thus there
		exist constants $0<a<b<\infty$,
		such that its Mellin transform
		\[
		\tilde{\psi}(s)
		=
		\int_a^b \psi(y)y^{s-1}\,\dd y,
		\]
		is an entire function.
		
		Since $\pi$ is unramified at every finite place, the functional equation for the completed standard \(L\)-function is
		\[
		\gamma_\pi(s)L(s,\pi)
		=
		\varepsilon_\pi
		\gamma_{\widetilde{\pi}}(1-s)
		L\left(1-s,\widetilde{\pi}\right),
		\qquad
		|\varepsilon_\pi|=1,
		\]
		On the line \(\Re s=2\), the Dirichlet series for \(L(s,\pi)\)
		converges absolutely.
		Thus
		\begin{align*}
			\sum_{n\geq 1}\lambda_\pi(n)\psi(n)
			=
			\frac{1}{2\pi i}
			\int_{(2)}
			\tilde{\psi}(s)
			\sum_{n\ge1}\lambda_\pi(n)n^{-s}\,\dd s
			=
			\frac{1}{2\pi i}
			\int_{(2)}
			\tilde{\psi}(s)L(s,\pi)\,\dd s.
		\end{align*}
		
		We next shift the contour from \(\Re s=2\) to \(\Re s=-c\).
		Since \(\pi\) is irreducible cuspidal, the standard \(L\)-function \(L(s,\pi)\)
		is entire.
		The fixed standard $L$-function is at most polynomial growth on every such strip \cite[Chapter~5]{IK}.  Repeated integration by parts, $\tilde{\psi}\left(s\right)=O_{\psi,A}\left(\left(1+|t|\right)^{-A}\right)$.
		Then
		\[
		\tilde{\psi}(s)L(s,\pi)
		\ll_{\pi,\psi}
		(1+|\Im s|)^{-2}.
		\]
		It follows
		that the horizontal integrals tend to zero as their height tends to
		infinity. On the line \(\Re s=-c\), the Dirichlet series $L\left(1-s,\pi\right)$ is absolutely convergent. Thus, applying the functional equation gives
		\begin{align*}
			\sum_{n\ge1}\lambda_\pi(n)\psi(n)
			&=
			\frac{\varepsilon_\pi}{2\pi i}
			\int_{(-c)}
			\tilde{\psi}(s)
			\frac{\gamma_{\widetilde{\pi}}(1-s)}
			{\gamma_\pi(s)}
			\sum_{n\ge1}
			\frac{\lambda_{\widetilde{\pi}}(n)}{n}n^s
			\,\dd s.
		\end{align*}
		Stirling's formula implies polynomial growth of the gamma quotient
		on the fixed line \(\Re s=-c\). This
		gives
		\begin{align*}
			\sum_{n\ge1}\lambda_\pi(n)\psi(n)
			=
			\sum_{n\ge1}
			\frac{\lambda_{\widetilde{\pi}}(n)}{n}
			\frac{\varepsilon_\pi}{2\pi i}
			\int_{(-c)}
			\tilde{\psi}(s)
			\frac{\gamma_{\widetilde{\pi}}(1-s)}
			{\gamma_\pi(s)}
			n^s\,\dd s.
		\end{align*}
	\end{proof}

		For $m\geq 3$, \cite[Theorem 1.1]{RY2015} shows the asymptotic expansion of $\Psi$. We need the following uniform version.
		\begin{lemma}\label{lem:uniform-kernel}
		Let $m\ge3$ and $\pi$ be the unitary full-level spherical irreducible cuspidal representation as in section \textup{\ref{introduction}}.
		Fix $0<a<b$, an integer $R>m/2$. For all $X>0$, $x>0$ with $xX\ge1$, and all
		$\psi\in C_c^\infty((0,\infty))$ satisfying
		$\supp\psi\subseteq[aX,bX]$ and $|\psi|\le1$,
		\begin{align}
			\Psi(x)
			=&x\sum_{h=0}^{R}\sum_{\omega\in\{-1,1\}}c_{\pi,h,\omega}
			\int_0^\infty\psi(y)(xy)^{1/(2m)-h/m-1/2}
			e\!\left(\omega m(xy)^{1/m}\right)\dd y\nonumber\\
			&+O_{\pi,m,R,\varepsilon,a,b}
			\left((xX)^{1/2-R/m+\varepsilon}\right)\label{eq:uniform-kernel}.
		\end{align}
		The constants $c_{\pi,h,\omega}$ include the root number. Neither they nor the remainder constant depend on any derivative of $\psi$.
	\end{lemma}
	\begin{proof}
		We follow the proof of Ren and Ye
		\cite[Theorem 1.1, Sections 2--4]{RY2015}.
		By \eqref{eq: archimedean factor} and the unitarity of $\pi$, we have
		\[
		\frac{\gamma_{\widetilde{\pi}}(1-s)}
		{\gamma_\pi(s)}
		=
		\pi^{ms-m/2}
		\prod_{j=1}^{m}
		\frac{
			\Gamma\left(\frac{1-s-\overline{\mu}_{\pi,j}}{2}\right)
		}{
			\Gamma\left(\frac{s-\mu_{\pi,j}}{2}\right)
		}.
		\]
		Changing $s$ to $1-2s$,	we obtain the gamma quotient
		\[
		G_\pi(s)
		=
		\prod_{j=1}^{m}
		\frac{
			\Gamma\left(s-\frac{\overline{\mu}_{\pi,j}}{2}\right)
		}{
			\Gamma\left(-s+\frac{1-\mu_{\pi,j}}{2}\right)
		},
		\]
		which has the same form as
		\cite[(2.2)]{RY2015}. 
		The archimedean Langlands parameters of $\pi$ satisfy the properties \eqref{eq: archimedean factor} and \eqref{eq: LRS bound}, which are same as those used in their proof.
		In particular, the bound
		\[
		|\Re\mu_{\pi,j}|
		\leq \frac12-\frac{1}{m^2+1}
		\]
		allows the choice of the integration contours
		as in (2.3)--(2.5) and (2.12)--(2.14) of
		\cite{RY2015}. Thus, the gamma quotient admits the
		expansion of the form (2.6) of \cite{RY2015},
		with coefficients depending on $\pi$. The subsequent computations of the integrals
		$H_j$ in Sections 3 and 4 of \cite{RY2015}
		do not involve the individual Langlands
		parameters and therefore apply to our transform.
		
			It remains to verify the error term is uniform over
		the stated family of test functions.
			Although Ren and Ye \cite[Theorem 1.1]{RY2015}
			state their asymptotic expansion for a fixed smooth
			weight function $\phi$, their proof actually yields
			a version uniform over all
			$\phi\in C_c^\infty((0,\infty))$ satisfying $\operatorname{supp}\phi\subseteq[a,b]$, $|\phi|\leq 1$.
			Indeed, writing $\psi(y)=\phi(y/X)$, we have,
			for any fixed $\sigma\in\mathbb R$,
			\[
			|\widetilde{\psi}(\sigma+it)|
			\leq X^\sigma\int_a^b v^{\sigma-1}\,\dd v
			\ll_{a,b,\sigma} X^\sigma,
			\]
			uniformly in $t$ and $\phi$.
			This is precisely the bound required in the
			estimates for the integral remainders in
			\cite[(2.16)--(2.19), (3.9)--(3.12) and (4.4)]{RY2015},
			including those arising from $H_j$ for $j\geq 2$.
			
			The residue contributions and the remainders
			arising from the asymptotic expansions of the
			Bessel functions are estimated by absolute
			integration over the fixed scaled support
			$[aX,bX]$, using only the bound
			$|\phi|\leq 1$.
			
			The rapid decay of $\widetilde{\psi}(s)$ is needed
			only to justify convergence and contour shifts
			for each individual smooth weight function,
			and does not enter the final remainder estimates. Thus, the error term
			\[
			O_{\pi,m,R,a,b,\varepsilon}
			\left((xX)^{1/2-R/m+\varepsilon}\right)
			\]
			is independent of the derivatives of $\phi$.
			In particular, the expansion remains valid
			uniformly for a family of smooth weight functions
			$\phi=\phi_\Delta$ satisfying
			$\phi_\Delta^{(j)}\ll_j\Delta^j$ for $j\geq 0$,
			with no additional dependence on $\Delta$
			in the error term.
	\end{proof}
	\begin{remark}
		Such uniformity is also implicit in the application
		of \cite[Theorem 1.1]{RY2015} in their Section 6,
		where a family of smooth weight functions satisfying
		 \cite[Eq (6.1)]{RY2015} is used in deriving \cite[Eq (6.3)]{RY2015}.
	\end{remark}
	\subsection{case $m=2$}
	Let $g$ be either a holomorphic Hecke cusp form on $\mathrm{SL}_2\left(\mathbb{Z}\right)$ or a
	weight zero Hecke--Maass cusp form on $\mathrm{SL}_2\left(\mathbb{Z}\right)$, and let
	$\pi=\pi_g$ be the associated cuspidal automorphic representation of
	$\mathrm{GL}_2(\mathbb A_{\mathbb{Q}})$. By \cite{GJ}, $L\left(s,g\right)=L\left(s,\pi_g\right)$. Applying the Voronoi summation formula of Kowalski–Michel–VanderKam in \cite[Theorem A.4]{KMV} to $g$ yields the following summation formula for the coefficients of $\pi$.
	\begin{equation}\label{eq:GL2-Voronoi}
		\sum_{n\geq 1}\lambda_{\pi}(n)\psi(n)
		=\sum_{n\geq 1}\lambda_{\pi}(n)
		\int_0^\infty\psi(y)
		\{J_{g}(4\pi\sqrt{ny})+K_{g}(4\pi\sqrt{ny})\}\dd y.
	\end{equation}
	For a holomorphic form of even weight $k$,
	$J_{g}(v)=2\pi i^kJ_{k-1}(v)$ and $K_{g}=0$.
	For a Maass form of eigenvalue $1/4+r^2$ and parity $\epsilon_{g}\in\{-1,1\}$,
	\begin{align}
		J_{g}(v)=-\frac\pi{\sin(\pi ir)}(J_{2ir}(v)-J_{-2ir}(v)),
		\qquad K_{g}(v)=4\epsilon_{g}\cosh(\pi r)K_{2ir}(v)\label{eq: define of J,K}.
	\end{align}
	At $r=0$ the formula in \cite[Theorem~A.4]{KMV} is
	$J_{g}(v)=-2\pi Y_0(v)$ and $K_{g}(v)=4\epsilon_{g}K_0(v)$.
	The functions $J_{\nu}$, $Y_\nu$ and $K_\nu$ have the normalizations of \cite{GR}.

		\section{Proof of Theorem \ref{thm:two}-\ref{thm:higher}}\label{Proof of the 3theorem}
		This section estimates sums with the standard coefficients $\lambda_\pi$. 
		Fix a nonnegative $\varrho\in C_c^\infty\left(\left(-1,1\right)\right)$ with integral $1$.
		For $X\ge2$, $X\le Y\le2X$, $2\leq\Delta\leq X$, let
		\begin{equation}\label{eq:cutoff-def}
			\tau=Y/X,\quad h=\Delta^{-1},\quad
			\varrho_h(t)=h^{-1}\varrho\left(t/h\right),\quad
			\phi_{\Delta,\tau}(t)=\int_{\mathbb{R}}{1_{(1,\tau]}\left(t-u\right)}\varrho_h(u)\dd u.
		\end{equation}
		It gives
		\begin{equation}\label{eq:cutoff-support}
			0\le \phi_{\Delta,\tau}\le1,\qquad
			\supp \phi_{\Delta,\tau}\subseteq[1-h,\tau+h]\subseteq[1/2,5/2].
		\end{equation}
		For integers $j\ge1$,
		\begin{align}
			\phi_{\Delta,\tau}^{(j)}(t)
			&=\varrho_h^{(j-1)}(t-1)-\varrho_h^{(j-1)}(t-\tau),\qquad
			\phi_{\Delta,\tau}^{(j)}\ll_{j,\varrho}\Delta^j.\label{eq:cutoff-bounds}
		\end{align}
		If $\tau-1>2h$, then on the interior region $t\in[1+h,\tau-h]$, one has $\phi_{\Delta,\tau}(t)=1$.
		And when $t\notin[1-h,\tau+h]$,
		we have $\phi_{\Delta,\tau}(t)=0$.
		Thus only in $|n-X|\le X/\Delta,
		|n-Y|\le X/\Delta$, the functions
		 $1_{(X,Y]}\left(n\right)$ and $\phi_{\Delta,\tau}\left(n/X\right)$ are different.
		
		If instead $\tau-1\leq 2h$,	the two transition regions overlap. We consider the interval
		$[1-h,\tau+h]$,
		\begin{align*}
			\tau+h-\left(1-h\right)=\tau-1+2h\leq 4h=\frac{4}{\Delta}.
		\end{align*}
		This means that it affects only
		$O\left(X/\Delta\right)$ integers.
		
		More precisely,
		\begin{align*}
			\sum_{X<n\le Y}\lambda_\pi(n)e\left(\alpha/n\right)-
			\sum_{n\ge1}
			\lambda_\pi(n)
			\phi_{\Delta,\tau}\left(n/X\right)e\left(\alpha/n\right)=\sum_{n\in E}
			\lambda_\pi(n)
			\left(1_{(X,Y]}\left(n\right)-\phi_{\Delta,\tau}\left(n/X\right)\right)e\left(\alpha/n\right),
		\end{align*}
		where
		\[
		E
		\subset
		\left\{n:\ |n-X|\le X/\Delta\right\}
		\cup
		\left\{n:\ |n-Y|\le X/\Delta\right\}.
		\]
		Cauchy--Schwarz together with $\Delta\leq X$, gives
		\begin{align}
			\sum_{X<n\le Y}\lambda_\pi(n)e\left(\alpha/n\right)=
			\sum_{n\ge1}
			\lambda_\pi(n)
			\phi_{\Delta,\tau}\left(n/X\right)e\left(\alpha/n\right)+O_{\pi}\left(X\Delta^{-1/2}\right)\label{eq: before voronoi}.
		\end{align}

	\begin{lemma}\label{estimate for X<n<Y}
		For $m\geq 2$, let $\pi$ be the irreducible unitary cuspidal automorphic representation defined as section$\,$\textup{\ref{introduction}}. $\phi_{\Delta,\tau}(x)\in C_c^\infty\left(\left(0,\infty\right)\right)$ satisfies \eqref{eq:cutoff-def}, \eqref{eq:cutoff-support}, \eqref{eq:cutoff-bounds}.
		 For $X<Y\leq 2X$, we have
		\begin{align*}
			\sum_{X<n\leq Y} \lambda_{\pi}\left(n\right) e\left(\alpha/n\right)  \ll_{{\pi},m} \left(|\alpha| X^{-1}\right)^{m/2}+X^{1-1/m}.
		\end{align*}
	\end{lemma}
		\begin{proof}
		Taking $\psi(n)=\phi_{\Delta,\tau}\left(n/X\right)e\left(\alpha/n\right)$,
			making change of variable $n = t^m X$ and putting \eqref{eq:uniform-kernel} into \eqref{eq: voronoi for higher degree}, for degree $m\geq 3$, one has
			\begin{align}
			\sum_{n\geq 1} \lambda_{\pi}\left(n\right) \psi\left(n\right)&= m \sum_{h=0}^{R}\sum_{\omega\in\{-1,1\}}c_{\pi,h,\omega} X^{1/(2m)+1/2-h/m} \sum_{n\geq 1} \frac{\lambda_{\tilde{\pi}}\left(n\right)}{n^{1/2+h/m-1/(2m)}} I_h\left( n;\omega\right)\nonumber\\& + O\left(X^{-R/m+1/2+\varepsilon} \sum_{n\geq 1} \frac{\bigl|\lambda_{\tilde{\pi}}\left(n\right)\bigr|}{n^{R/m+1/2-\varepsilon}}\right)\label{eq: after change the order of sum}.
		\end{align}
			where
			\begin{align*}
				I_h\left(n; \omega\right) = \int_0^{\infty} t^{m/2-1/2-h} \phi_{\Delta,\tau}\left(t^m\right) e\left(\alpha \left(Xt^m\right)^{-1} +\omega m\left(nX\right)^{1/m} t\right) \,\dd t.
			\end{align*}

			For degree $m=2$, using \eqref{eq:GL2-Voronoi}, \eqref{eq: define of J,K} following the argument of \cite[Eq (4.2)]{RY2010} and \cite[Eq (3.3)-(3.5)]{SW} respectively for holomorphic Hecke and Hecke-Maass case, we obtain
				\begin{align*}
			\sum_{n\geq 1} \lambda_{\pi}\left(n\right) \psi\left(n\right)
				&= c_0X^{\frac{3}{4}}\sum_{n=1}^{\infty}\lambda_{\pi}(n) n^{-\frac{1}{4}}  \left( I_0\left(n;+\right) - iI_0\left(n;-\right) \right) \nonumber\\
				&\quad + c_1X^{\frac{1}{4}} \sum_{n=1}^{\infty}\lambda_{\pi}(n)n^{-\frac{3}{4}}  \left( I_1\left(n;+\right) + iI_1\left(n;-\right) \right) + O\left( X^{-\frac{1}{4}}  \right)+ O_{\pi}\left(1\right),
			\end{align*}
			where
			\begin{align}
				I_h\left(y;\omega\right)&= \int_0^\infty t^{ 1/2-h} \phi_{\Delta,\tau}(t^2) e\left(\alpha \left(Xt^2\right)^{-1} + 2\omega\sqrt{yX} t\right) \mathrm{d}t,\quad h=0,1\label{eq: define of I0, I1}.
			\end{align}
			Here for $\pi$ associated to holomorphic Hecke cusp form $g$, one has
			\[
			c_0 = (-1)^k (1+i), \qquad c_1 = \frac{(-1)^{k+1}}{32\pi} (1-i)(2k-1)(2k-3).
			\]
			 And, for $\pi$ associated to Hecke-Maass cusp form $g$, one has
			\[
			c_0 = 1 + \mathrm{i}, \quad c_1 = \frac{(1 - \mathrm{i})(16r^2 + 1)}{32\pi}.
			\]
			This combing with \eqref{eq: after change the order of sum}, for $m\geq 2$, one just need to estimate the following sum
			\begin{align}
				\sum_{n\geq 1} \lambda_{\pi}\left(n\right) \psi\left(n\right)=\sum_{j\in J_m}\sum_{\omega=\pm}c_{m,j,\omega}X^{1/\left(2m\right)+1/2-j/m}\sum_{n\geq 1}\lambda_{\tilde{\pi}}(n)n^{1/\left(2m\right)-1/2-j/m} I_j\left(n;\omega\right)+E_m\label{eq:union sum},
			\end{align}
			where $	J_2=\{0,1\}$ and $J_m=\{0,1,\cdots,R\}$ for $m\geq 3$. Here,
			\begin{align*}
				E_2=O_{\pi}\left(1 \right),\quad E_m=O\left(X^{-R/m+1/2+\varepsilon} \sum_{n\geq 1} \frac{|\lambda_{\tilde{\pi}}\left(n\right)|}{n^{R/m+1/2-\varepsilon}}\right) \quad m\geq 3,
			\end{align*}
			while 
			\begin{align}
				I_j\left(n; \omega\right) = \int_0^{\infty} t^{m/2-1/2-j} \phi_{\Delta,\tau}\left(t^m\right) e\left(\alpha \left(Xt^m\right)^{-1} +\omega  m\left(nX\right)^{1/m}t\right) \,\dd t .
			\end{align}
			
			By Lemma~\ref{lem:majorant}, unitarity, and Cauchy--Schwarz,
			$\sum_{n\le X}|\lambda_{\widetilde\pi}(n)|\ll_\pi X$ for
			$X\ge1$. Thus, with $\delta\coloneq 1/2+R/m-\varepsilon>1$,
			\[
			\sum_{n\ge1}
			\frac{|\lambda_{\widetilde\pi}(n)|}{n^{\delta}}=\sum_{\ell\leq 0}\sum_{2^{\ell}<n\leq 2^{\ell+1}}\frac{|\lambda_{\widetilde\pi}(n)|}{n^{\delta}}
			\ll_\pi \sum_{\ell\ge0}2^{\ell(1-\delta)}<\infty.
			\]
			Thus for $R>m/2$, taking $1/2+R/m-\varepsilon>1$, then $O$-term in \eqref{eq: after change the order of sum} is $O_{\pi,m,R,\varepsilon}\left(1\right)$.

			Next, we estimate the integral $I_{j}\left(n;\omega\right)$. For $h, g \in \mathrm{C}^{\infty}\left(\mathbb{R}\right)$ and $h$ is supported on $[a, b] \subset \left(0, \infty\right)$. Suppose $g'(x) \neq 0$ for $x \in [a, b]$. By repeated partial integrating by parts, one obtains for $\ell \geq 0$ that
			\begin{align}
				\int_0^{\infty} h(t) e(g(t))\, \dd t = \left(-\frac{1}{2\pi i}\right)^{\ell} \int_0^{\infty} h_{\ell}(t) e(g(t)) \,\dd t\label{eq: estimate of integral},
			\end{align}
			where $h_0(t) = h(t)$ and
			\begin{align*}
				h_{\ell}(t) = \left( \frac{h_{\ell-1}(t)}{g'(t)} \right)' , \quad j \geq 1.
			\end{align*}
			For $I_j\left(n;\omega\right)$, let $h\left(t\right) = \phi_{\Delta,\tau}\left(t^m\right)t^{m/2-1/2-j}$ and $g\left(t\right) = \alpha \left(Xt^m\right)^{-1} + \omega m\left(nX\right)^{1/m}t$,  thus one has
			\begin{align*}
				g'(t)=-\alpha mX^{-1}t^{-m-1}+\omega m\left(nX\right)^{1/m},\quad
				g''(t)=m(m+1)\alpha X^{-1}t^{-m-2}.
			\end{align*}
			For $\omega=\operatorname{sgn}(\alpha)$, it follows that 
			\begin{align*}
			 \left(nX\right)^{1/m}=|\alpha| X^{-1}t^{-m-1}.
			\end{align*}
			Since supp $\phi_{\Delta,\tau}\subset{[1/2,5/2]}$, then we have
			\begin{align}
				 n\in\left[\left(2/5\right)^{2m+1}\left(|\alpha|/X\right)^mX^{-1},2^{2m+1}\left(|\alpha|/X\right)^mX^{-1}\right],\qquad n^{*}=2^{2m+1}\left(|\alpha|/X\right)^mX^{-1}\label{eq: define of n*}.
			\end{align}
			Thus for $\alpha\omega<0$ or $\alpha\omega>0$ but $n>n^{*}$, one has
			\begin{align*}
				\bigl|g'(t)\bigr|\gg_{m} \max\{\alpha X^{-1},(nX)^{1/m}\}\gg_{m} (nX)^{1/m},\quad
				\bigl|g''(t)\bigr|\gg_{m} \alpha X^{-1}.
			\end{align*}
			By using \eqref{eq:cutoff-bounds} and \eqref{eq: estimate of integral},
			\begin{align}
				I_j\left(n;\omega\right)
				\ll_{\ell} \int_0^{\infty} |h_{\ell}\left(t\right)|  \,\dd t
				\ll_{m,j,\ell} \Delta^{\ell-1}\left(nX\right)^{-\ell/m} \label{eq: ettimate of I}.
			\end{align}
			The contribution of the terms $n>n^{*}$ to \eqref{eq:union sum} is bounded by
			\begin{align*}
				 X^{1/2+1/\left(2m\right)} \sum_{n>n^{*}} \frac{|\lambda_{\tilde{\pi}}\left(n\right)|}{n^{1/2-1/\left(2m\right)}}\Delta^{\ell-1}\left(nX\right)^{-\ell/m}.
			\end{align*}
			As for $n\leq n^{*}$, we apply \eqref{eq: estimate of integral} to bound the term in \eqref{eq:union sum} with $\alpha\omega<0$, we have that
			\begin{align}
			\sum_{n\geq 1} \lambda_{\pi}\left(n\right) \psi\left(n\right)
				=\sum_{j\in J_m}\sum_{\omega=\pm\operatorname{sgn}(\alpha)}c_{m,j,\omega}X^{1/\left(2m\right)+1/2-j/m}\sum_{n\geq 1 }\lambda_{\tilde{\pi}}(n)&n^{1/\left(2m\right)-1/2-j/m}\nonumber\\ \times I_j\left(n;\omega\right)+O_{\pi,m,R,\varepsilon}(1)\label{eq: sum with alphaw>0 and alphaw<0}.
			\end{align}
			Thus for $n<n^{*}$, the term with $\alpha\omega<0$ is
			\begin{align}
				\sum_{j\in J_m}c_{m,j,-\omega_{\alpha}}X^{1/\left(2m\right)+1/2-j/m}\sum_{n\leq n^{*} }\lambda_{\tilde{\pi}}(n)n^{1/\left(2m\right)-1/2-j/m}I_j\left(n;-\omega_{\alpha}\right),
			\end{align}
			where $\omega_{\alpha}=\operatorname{sgn}(\alpha)$. It is bounded by
			\begin{align*}
				X^{1/2+1/\left(2m\right)} \sum_{n\leq n^{*}} \frac{|\lambda_{\tilde{\pi}}\left(n\right)|}{n^{1/2-1/\left(2m\right)}}\Delta^{\ell-1}\left(nX\right)^{-\ell/m}.
			\end{align*}
			Since $R>m/2$, we just assume $R=[m/2]+1$ in the following estimate.
			We set $\ell = 1$ for $n \leqslant H$ and $\ell = R+1$ for $n > H $. By choosing $H= \Delta^m X^{-1}$, the contribution of the terms $n>n^{*}$ and $n<n^{*}$ with $\alpha\omega<0$ to \eqref{eq:union sum} is bounded by
			\begin{align}
				&\ll X^{1/2-1/\left(2m\right)} \sum_{n \leq H} \frac{|\lambda_{\tilde{\pi}}\left(n\right)|}{n^{1/2+1/\left(2m\right)}} \nonumber\\
				&\quad +
				X^{-1/\left(2m\right)+1/2-R/m} \Delta^{R} \sum_{n > H} \frac{|\lambda_{\tilde{\pi}}\left(n\right)| }{n^{1/2+R/m+1/\left(2m\right)}} \nonumber\\
				&\ll \Delta^{\left(m-1\right)/2}\label{eq: estimate of omegabeta>0},
			\end{align}
			where the implied constant depends on $\pi$, $m$. 
				 This together with \eqref{eq: sum with alphaw>0 and alphaw<0} shows that
				 \begin{align}
				 		\sum_{n\geq 1} \lambda_{\pi}\left(n\right) \psi\left(n\right)
				 	&=\sum_{j\in J_m}c_{m,j,\omega_{\alpha}}X^{1/\left(2m\right)+1/2-j/m}\sum_{n\leq n^{*} }\lambda_{\tilde{\pi}}(n)n^{1/\left(2m\right)-1/2-j/m}I_j\left(n;\omega_{\alpha}\right)\nonumber\\&+ O_{\pi,m}\left(\Delta^{\left(m-1\right)/2}\right) \label{eq: remain main term}.
				 \end{align}
			If $n^{*}<1$, the main term will disappear. While $n^{*}\geq 1$, by Lemma \ref{4lemma}, one has 
			\begin{align*}
			\int_0^{\infty} h\left(t\right)e\left(g(t)\right) \,\dd t=\int_0^{\infty} h\left(t\right) \,\dd \left(\int_{0}^{t}e\left(g(u)\right)\dd u\right)\ll_{m,j}\left(\frac{|\alpha|}{X}\right)^{-1/2}.
			\end{align*}
			Putting this and \eqref{eq: define of n*} into \eqref{eq: remain main term}, then the main term is bounded by
			\begin{align*}
				 X^{1/\left(2m\right)+1/2} \sum_{1 \leqslant n \leq n^{*}} \frac{|\lambda_{\tilde{\pi}}\left(n\right)| }{n^{1/2-1/\left(2m\right)}}\left(\frac{|\alpha|}{X}\right)^{-1/2}\ll_{m} \left(\frac{|\alpha|}{X}\right)^{m/2}.
			\end{align*}
			 Since $2\leq \Delta\leq X$, taking $\Delta=\max\{2,X^{2/m}\}$, \eqref{eq: before voronoi} and \eqref{eq: remain main term} show that
		    \begin{align}
		    	\sum_{X<n\leq Y}\lambda_{\pi}\left(n\right)e\left(\alpha/n\right)\ll_{\pi,m} \left(|\alpha|/X\right)^{m/2}+X^{1-1/m}\label{eq: used for S}.
		    \end{align}
		    \end{proof}
			\begin{remark}
				For degree $m=2$, if we use the well-Known bound $\bigl|\lambda_\pi(n)\bigr|\ll n^{\varepsilon}$ for $\pi$ attached to a holomorphic Hecke cusp, the error term in \eqref{eq: before voronoi} will be $O\left(X^{1+\varepsilon}\Delta^{-1}\right)$. Then one obtains
				\begin{align*}
						\sum_{X<n\leq Y}\lambda_{\pi}\left(n\right)e\left(\frac{\alpha}{n}\right)\ll_{\pi} \frac{|\alpha|}{X}+X^{1/3+\varepsilon}.
				\end{align*}
				Similarly, for $\pi$ attached to a Hecke-Maass cusp form, we use the well-Known bound $\bigl|\lambda_\pi(n)\bigr|\ll n^{7/64+\varepsilon}$, the error term in \eqref{eq: before voronoi} will be $O\left(X^{1+\theta}\Delta^{-1}\right)$ with $\theta=7/64+\varepsilon$. Then one obtains
				\begin{align*}
					\sum_{X<n\leq Y}\lambda_{\pi}\left(n\right)e\left(\frac{\alpha}{n}\right)\ll_{\pi} \frac{|\alpha|}{X}+X^{\frac{71}{192}+\varepsilon}.
				\end{align*}
			\end{remark}
			\subsection{The two Type I sums}
			\begin{align*}
				S_{1,\pi}\left(N\right)=\sum_{b\leq N^{\eta}}\mu_\pi\left(b\right)\sum_{N/b<a\leq 2N/b}\lambda_\pi\left(a\right)e\left(\frac{\beta}{ab}\right)\log a,
			\end{align*}
			Applying Lemma \ref{lem:majorant}, Lemma \ref{estimate for X<n<Y} and partial summation, we obtain the upper bound
			\begin{align*}
				S_{1,\pi}&\ll \log N \sum_{b\leq N^{\eta}}|\mu_\pi\left(b\right)| \max_{N/b < t \leq 2N/b} \left| \sum_{N/b \leq a \leq t} \lambda_\pi\left(a\right) e\left(\frac{\beta}{ab}\right) \right|\\
				&\ll \sum_{b\leq N^{\eta}}|\mu_\pi\left(b\right)|\log N \left(N^{-m/2} |\beta|^{m/2}+N^{1-1/m} b^{-1+1/m}\right)\\
				&\ll \left(N^{-m/2+\eta} |\beta|^{m/2}+N^{1+\left(\eta-1\right)/m}\right)\log N,
			\end{align*}
			where the implied constant depends on $\pi$ and $m$.
			
			For $S_{2,\pi}$, one only needs to estimate the following sum
			\begin{align*}
				S_{2,\pi}=-\sum_{u \leq N^{\eta}} \xi(u) \sum_{N/u<v \leq 2N/u} \lambda_\pi\left(v\right) \, e\left(\frac{\beta}{uv}\right),
			\end{align*}
			where
			\begin{align*}
				\xi(u)= \sum_{bc=u} \mu_\pi\left(b\right) \Lambda_\pi\left(c\right)=-\mu_\pi(u)\log u,
			\end{align*}
			Thus by Lemma \ref{lem:majorant}, Lemma \ref{estimate for X<n<Y} and partial summation one has
			\begin{align*}
				S_{2,\pi}&\ll \sum_{u \leq N^{\eta}} |\xi(u)|\left(\left(|\beta| N^{-1}\right)^{m/2}+N^{1-1/m}u^{-1+1/m}\right)\\
				&\ll \left(N^{-m/2+\eta}|\beta|^{m/2}+N^{1+\left(\eta-1\right)/m}\right)\log N,
			\end{align*}
			where the implied constant depends on $\pi$ and $m$. 
			
			\subsection{The two Type II sums}
				For $S_{3,\pi}$ and $S_{4,\pi}$, one only needs to estimate the following sum
			\begin{align*}
				S_{\text{dyadic}}=\mathop{\sum\sum}_{\substack{U<u\leq 2U\\V<v\leq 2V\\N<uv\leq 2N}}\xi(u)\gamma(v)e\left(\frac{\beta}{uv}\right),
			\end{align*}
			where $\xi\left(u\right)$ is
			\begin{align*}
				\sum_{\substack{u=bc\\b,c\leq N^{\eta}}}\mu_{\pi}(b)\Lambda_{\pi}(c) \text{ and } \sum_{\substack{u=ac\\c>N^{\eta}}}\lambda_{\pi}(a)\Lambda_{\pi}(c),
			\end{align*}
			and $\gamma\left(v\right)$ is $\lambda_{\pi}(a) \text{ and } \mu_{\pi}\left(b\right)$
			for $S_{3,\pi}$ and $S_{4,\pi}$, respectively. Here, $N^{\eta}\ll U\ll N^{2\eta}$, $N^{1-2\eta}\ll V\ll N^{1-\eta}$, $UV\asymp N$ for $S_{3,\pi}$, $N^{\eta}\ll U\ll N^{1-\eta}$, $N^{\eta}\ll V\ll N^{1-\eta}$, $UV\asymp N$ for $S_{4,\pi}$.

			 By applying Lemma \ref{3eq: treatment of the Type II sums}, together with \eqref{eq:truncated-gammas} and \eqref{eq:gamma-norms} one obtains
			 \begin{align*}
			 	S_{\text{dyadic}}\ll_{\pi} \left(|\beta|^{1/2} + N^{1-\eta/2} + |\beta|^{-1/2}N^{3/2}\right) \log^{2}N.
			 \end{align*}
			 	Since $UV\asymp N$, there are $O\left(\log N\right)$ many dyadic intervals. Summing up all the dyadic intervals, one obtains
			\begin{align*}
				S_{3,\pi}\left(N\right) + S_{4,\pi}\left(N\right)
				&\ll_{\pi} \left(|\beta|^{1/2} + N^{1-\eta/2} + |\beta|^{-1/2}N^{3/2}\right) \log^{3}N.
			\end{align*}
			Thus one obtains
			\begin{align*}
			S_{\pi}\left(N;\beta\right)
				&\ll_{\pi,m} \left(N^{-m/2+\eta}|\beta|^{m/2}+N^{1+\left(\eta-1\right)/m}\right)\log N+\left(|\beta|^{1/2} + N^{1-\eta/2} + |\beta|^{-1/2}N^{3/2}\right) \log^{3}N.
			\end{align*}
			\begin{proof}[Proof of Theorem \textup{\ref{thm:two}-\ref{thm:higher}}]
				
			We choose
				\begin{align*}
					\eta=\begin{cases}
						\frac{1}{3}\quad\text{ if }\quad m=2,3,4,\\\frac{2}{m+2}\quad\text{ if }\quad m\geq 5.
					\end{cases}
				\end{align*}
				With these choices, the estimates obtained above give
				\begin{align}
					S_\pi(N;\beta)
					\ll_{m,\pi}&\,
					N^{-m/2+\eta}|\beta|^{m/2}\log N \nonumber\\
					&+
					\left(
					|\beta|^{1/2}
					+N^{1-\eta/2}
					+|\beta|^{-1/2}N^{3/2}
					\right)(\log N)^3 .
					\label{eq:corrected-final-prebound}
				\end{align}
				Here the term
				\(
				N^{1+(\eta-1)/m}\log N
				\)
				arising from the Type I estimates has been absorbed into
				\(
				N^{1-\eta/2}(\log N)^3
				\)
				for the above choices of $\eta$.
				
				We first consider the case \(m=2\). Taking \(\eta=1/3\) in
				\eqref{eq:corrected-final-prebound}, we obtain
				\[
				S_\pi(N;\beta)
				\ll_{\pi}
				|\beta|N^{-2/3}\log N
				+
				\left(
				N^{5/6}
				+|\beta|^{1/2}
				+|\beta|^{-1/2}N^{3/2}
				\right)(\log N)^3.
				\]
				If \(0<|\beta|\leq N^{5/3}\), then $|\beta|^{1/2}\leq N^{5/6}$.
				Thus,
				\[
				S_\pi(N;\beta)
				\ll_{\pi}
				|\beta|N^{-2/3}\log N
				+
				\left(
				N^{5/6}
				+|\beta|^{-1/2}N^{3/2}
				\right)(\log N)^3.
				\]
				This proves the first assertion of Theorem \ref{thm:two}.
				
				Now suppose that
				\[
				c_2N(\log N)^8
				\leq |\beta|
				\leq
				\frac{c_1N^{5/3}}{(\log N)^2}.
				\]
				Then
				\[
				|\beta|N^{-2/3}\log N
				\leq
				c_1\frac{N}{\log N},\quad 	|\beta|^{-1/2}N^{3/2}(\log N)^3
				\leq
				c_2^{-1/2}\frac{N}{\log N}.
				\]
			   Thus, one has
				\[
				S_\pi(N;\beta)
				=
				O_{\pi,c_1,c_2}\!\left(\frac{N}{\log N}\right),
				\]
				which proves the second assertion of Theorem \ref{thm:two}.
				
				We next assume that \(m\geq 3\). For \(m=3,4\), we take
				\(\eta=1/3\), while for \(m\geq5\), we take
				\(\eta=2/(m+2)\). Put
				\[
				E_{m,\eta}
				=
				\frac{m-2+(3-m)\eta}{2}.
				\]
				For these choices of \(\eta\), one has \(E_{m,\eta}>0\).
				
				If $|\beta|\leq N^{2-\eta}$,
				then
				\[
				|\beta|^{1/2}(\log N)^3
				\leq
				N^{1-\eta/2}(\log N)^3.
				\]
				If instead $	|\beta|>N^{2-\eta}$,
				then
				\begin{align*}
					\frac{|\beta|^{1/2}(\log N)^3}
					{N^{-m/2+\eta}|\beta|^{m/2}\log N}
					&\leq
					N^{-E_{m,\eta}}(\log N)^2
					\ll_m 1.
				\end{align*}
				Thus the term
				\(
				|\beta|^{1/2}(\log N)^3
				\)
				can be absorbed into the other terms in
				\eqref{eq:corrected-final-prebound}, with an implied constant depending only on \(m\) and \(\pi\).
				
				For \(m=3,4\), this gives
				\[
				S_\pi(N;\beta)
				\ll_{m,\pi}
				N^{-m/2+1/3}|\beta|^{m/2}\log N
				+
				\left(
				N^{5/6}
				+|\beta|^{-1/2}N^{3/2}
				\right)(\log N)^3.
				\]
				If
				\[
				c_2N(\log N)^8
				\leq |\beta|
				\leq
				\frac{c_1N^{1+4/(3m)}}{(\log N)^{4/m}},
				\]
				then
				\[
				S_\pi(N;\beta)
				=
				O_{m,\pi,c_1,c_2}\!\left(\frac{N}{\log N}\right).
				\]
				
				Finally, let \(m\geq5\). Since $1-\eta/2=\left(m+1\right)/\left(m+2\right)$,
				we obtain
				\[
				S_\pi(N;\beta)
				\ll_{m,\pi}
				N^{-m/2+2/(m+2)}|\beta|^{m/2}\log N
				+
				\left(
				N^{(m+1)/(m+2)}
				+|\beta|^{-1/2}N^{3/2}
				\right)(\log N)^3.
				\]
				If
				\[
				c_2N(\log N)^8
				\leq |\beta|
				\leq
				\frac{c_1N^{1+2/(m+2)}}{(\log N)^{4/m}},
				\]
				then
				\[
				S_\pi(N;\beta)
				=
				O_{m,\pi,c_1,c_2}\!\left(\frac{N}{\log N}\right).
				\]
				This completes the proof of Theorems \ref{thm:two} and
				\ref{thm:higher}.
		\end{proof}
		\section{An application to prescribed large prime factors}\label{sec:application}
		We prove Corollary~\ref{cor:application} using only Theorem~\ref{thm:classical}.
		Throughout this section the interval length $h$ is real.
		
		\begin{lemma}\label{lem:ET}
			Let $I=[u,v)$ with $0\le u\le v\le1$. Let $(x_j)_{j\in\mathcal J}$ be a finite real family and $(w_j)_{j\in\mathcal J}$ a family of nonnegative real weights.
			For every integer $H\ge1$,
			\begin{equation}\label{eq:weighted-ET}
				\left|\sum_jw_j\left(1_I\left(\{x_j\}\right)-(v-u)\right)\right|
				\ll\frac{\sum_jw_j}{H+1}
				+\sum_{h=1}^{H}\frac1h\left|\sum_jw_je\left(hx_j\right)\right|.
			\end{equation}
			The constant is absolute, and the assertion includes points at either endpoint.
		\end{lemma}
		\begin{proof}
			We firstly find trigonometric polynomials to approximate $1_I\left(\{x_j\}\right)$.
			A real trigonometric polynomial \cite{Nikolskii1975} of degree at most $H$ is a function 	
			\[
			T(z)=\sum_{k=-H}^{H} c_k e^{ikz}.
			\]
		The same trigonometric polynomial can be written as
			\[
			P(t)
			=
			T(2\pi t)
			=
			\sum_{k=-H}^{H} c_k e(kt).
			\]
			Moreover, if the trigonometric polynomial is real-valued, then its Fourier coefficients satisfy $c_{-k}=\overline{c_k}$, for $0\le k\le H$.
			Define the periodic sawtooth by
			\begin{align}
				\mathfrak s(t)=
				\begin{cases}
					\{t\}-1/2,\quad &t\notin \mathbb{Z},\nonumber\\
					0,\quad &t\in \mathbb{Z},
				\end{cases}
			\end{align}
			thus one gets
			\begin{align*}
				1_I(\{t\})=v-u+\mathfrak s(t-v)-\mathfrak s(t-u),\quad t\neq u,v.
			\end{align*}

			By Vaaler's one-sided approximation theorem~\cite{Vaaler}, in the form recorded in \cite[Theorem~1, $n=0$, and (1.4)]{Carneiro}, there exist real trigonometric polynomials $P_1\left(x;H,0\right)$, $P_1\left(x;H,1\right)$ of degree at most $H$ satisfying
			\begin{align*}
				\mathfrak s_H^-\coloneq P_1\left(t;H,0\right)\leq \mathcal{B}_1(t)\leq P_1\left(t;H,1\right)\coloneq\mathfrak s_H^+,
			\end{align*}
			where
			\begin{align*}
				\mathcal{B}_1(t)=\begin{cases}
						\{t\}-1/2,\quad &t\notin \mathbb{Z},\\
					-1/2,\quad &t\in \mathbb{Z}.
				\end{cases}
			\end{align*}
			 Thus for $t\notin\mathbb{Z}$, one obtains
			\begin{equation}\label{eq:saw-one-sided}
				\mathfrak s_H^-\le\mathfrak s\le\mathfrak s_H^+,
				\qquad
				\int_0^1(\mathfrak s_H^+-\mathfrak s)\dd t
				=\int_0^1(\mathfrak s-\mathfrak s_H^-)\dd t=\frac1{2(H+1)}.
			\end{equation}
			For $m\in\mathbb{Z}$, one has
			\begin{align}
				\lim_{t\to m^{+}}\mathfrak{s}(t)=-1/2,\quad \lim_{t\to m^{-}}\mathfrak{s}(t)=1/2.
			\end{align}
			Since the trigonometric polynomial is continue, then
			\begin{align*}
				s_H^-(m)=\lim_{t\to m^{+}}\mathfrak{s}_H^-(t)\leq \lim_{t\to m^{+}}\mathfrak{s}(t)=-1/2\leq 0=\mathfrak{s}(m),
			\end{align*}
			the other side is similar. Thus
			  \eqref{eq:saw-one-sided} is valid for $t\in\mathbb{R}$. Then for $0<v-u<1$, we define
			  \begin{align}
			  P_H^+(t)=v-u+\mathfrak s_H^+(t-v)-\mathfrak s_H^-(t-u),\qquad
			  P_H^-(t)=v-u+\mathfrak s_H^-(t-v)-\mathfrak s_H^+(t-u).
			  \end{align}
			 This identity
			  and \eqref{eq:saw-one-sided} give
			  \begin{align}
			  	P_H^-\le 1_I\left(\{x_j\}\right)\le P_H^+\label{eq: approximate by P}.
			  \end{align}	
			    Since $P_H^\pm$ are continuous, then at the endpoint
			    \begin{align*}
			    	P_H^-(u)&=\lim_{t\to u^{-}}P_H^-(t)\leq 0\leq 1_I\left(\{x_j\}\right)\leq 1\leq \lim_{t\to u^{+}} P_H^+(u)=P_H^+(u),\\
			    	P_H^-(v)&=\lim_{t\to v^{+}}P_H^-(t)\leq 0\leq 1_I\left(\{x_j\}\right)\leq 1\leq \lim_{t\to v^{-}} P_H^+(v)=P_H^+(v).
			    \end{align*}
			     The inequalities \eqref{eq: approximate by P} holds for all $\{t: \{t\}\in I\}$.
			    
			     Here, the Fourier expansion of $P_H^{\pm}$ are
			  \begin{align}
			  	P_H^+(t)&=v-u+\sum_{k=-H}^{H}c_k\left(\mathfrak s_H^+\right)e\left(-kv\right)e\left(kt\right)-\sum_{k=-H}^{H}c_k\left(\mathfrak s_H^-\right)e\left(-ku\right)e\left(kt\right),\nonumber\\
			  		P_H^-(t)&=v-u+\sum_{k=-H}^{H}c_k\left(\mathfrak s_H^-\right)e\left(-kv\right)e\left(kt\right)-\sum_{k=-H}^{H}c_k\left(\mathfrak s_H^+\right)e\left(-ku\right)e\left(kt\right)\label{eq: Fourier expansion of P}.
			  \end{align}

			For an integrable periodic function $f$ write Fourier coefficient
			$c_k(f)=\int_{0}^{1}f(t)e(-kt)\dd t$.
			Integration by parts gives
			\begin{align}
				c_k(\mathfrak s)=\int_{0}^{1}\mathfrak{s}(t)e(-kt)\dd t=\int_{0}^{1}\left(t-\frac{1}{2}\right)e(-kt)\dd t=-\frac{1}{2\pi i k}\label{eq: Fourier coefficients of s},
			\end{align}
			 for $k\neq 0$, $|k|\leq H$.
			The identities in \eqref{eq:saw-one-sided} imply
			\begin{align}
			|c_k(\mathfrak s_H^\pm)-c_k(\mathfrak s)|\le\frac1{2(H+1)},
			\qquad
			c_0(\mathfrak s_H^\pm)=\pm\frac1{2(H+1)}\label{eq: Fourier coefficients of s_H}.
			\end{align}
			Multiply the inequalities \eqref{eq: approximate by P} by $w_j\ge0$ and sum,
			\begin{align}
				\sum_{j}w_jP_H^-\le \sum_{j}w_j1_I\left(\{x_j\}\right)\le \sum_{j}w_jP_H^+\label{eq: multiply by w}.
			\end{align}
			Putting \eqref{eq: Fourier expansion of P}, \eqref{eq: Fourier coefficients of s} and \eqref{eq: Fourier coefficients of s_H} into the inequality in \eqref{eq: multiply by w} gives
			\begin{align*}
				\sum_{j}w_j\left(1_I\left(\{x_j\}\right)-\left(v-u\right)\right)&\leq \sum_{j}w_j\sum_{k=-H}^{H}\left(c_k\left(\mathfrak{s}_H^+\right)e\left(-kv\right)-c_k\left(\mathfrak{s}_H^-\right)e\left(-ku\right)\right)e\left(kx_j\right)\nonumber\\
				&\ll \frac{\sum_{j}w_j}{H+1}+\sum_{|k|=1}^{H}\frac{1}{|k|}\left|\sum_{j}w_je\left(kx_j\right)\right|,
			\end{align*}
			and
			\begin{align*}
				-\sum_{j}w_j\left(1_I\left(\{x_j\}\right)-\left(v-u\right)\right)&\leq \sum_{j}w_j\sum_{k=-H}^{H}\left(c_k\left(\mathfrak{s}_H^+\right)e\left(-ku\right)-c_k\left(\mathfrak{s}_H^-\right)e\left(-kv\right)\right)e\left(kx_j\right)\nonumber\\
				&\ll \frac{\sum_{j}w_j}{H+1}+\sum_{|k|=1}^{H}\frac{1}{|k|}\left|\sum_{j}w_je\left(kx_j\right)\right|.
			\end{align*}
			These inequalities give that
			\begin{align*}
				\left|\sum_{j}w_j\left(1_I\left(\{x_j\}\right)-\left(v-u\right)\right)\right|\ll \frac{\sum_{j}w_j}{H+1}+\sum_{|k|=1}^{H}\frac{1}{|k|}\left|\sum_{j}w_je\left(kx_j\right)\right|.
			\end{align*}
			Since weight $w_j$ is real, by complex conjugation, giving \eqref{eq:weighted-ET}.

			For $u=v$ and for $I=[0,1)$ take respectively the constant polynomials $P_H^{\pm}=0$ and $1$ to approximate $1_I\left(\{x_j\}\right)$.
			Then, we finish the proof of Lemma \ref{lem:ET}.
		\end{proof}
		
		\begin{lemma}\label{lem:unweight}
			For $N\ge3$,
			\begin{equation}\label{eq:prime-powers}
				\sum_{\substack{N<p^k\le2N\\k\ge2}}\log p\ll N^{1/2}\log N,
				\qquad\sum_{N<n\le2N}\Lambda(n)\ll N.
			\end{equation}
			If $c_p\in\mathbb{C}$ and $F(t)=\sum_{N<p\le t}c_p\log p$ satisfies
			$|F(t)|\leq A$ for every $N\le t\le2N$, then
			\begin{equation}\label{eq:unweight}
				\left|\sum_{N<p\le Y}c_p\right|\le\frac{A}{\log N}
				\qquad(N\le Y\le2N).
			\end{equation}
		\end{lemma}
		\begin{proof}
			Let $\vartheta(x)=\sum_{p\le x}\log p$ and the estimate is $\vartheta(x)\ll x$ (see \cite{IK}). The prime powers contribute in \eqref{eq:prime-powers} at most
			\[
			\vartheta((2N)^{1/2})+
			\sum_{3\le k\le\log(2N)/\log2}\vartheta((2N)^{1/k})
			\ll N^{1/2}+N^{1/3}\log N\ll N^{1/2}\log N.
			\]
			Adding the prime terms proves the second assertion of \eqref{eq:prime-powers}.
			For \eqref{eq:unweight}, partial summation gives
			\[
			\sum_{N<p\le Y}c_p
			=\frac{F(Y)}{\log Y}+\int_N^Y\frac{F(t)}{t(\log t)^2}\dd t.
			\]
			Its absolute value is 
			\begin{align*}
				\left|\sum_{N<p\le Y}c_p\right|\leq A\left(\frac{1}{\log Y}+\int_N^Y\frac{1}{t(\log t)^2}\dd t\right)=\frac{A}{\log N}.
			\end{align*}
		\end{proof}
		
		\begin{lemma}\label{lem:reciprocal-interval}
			For sufficiently large real $X$, let
			$X^{3/2}\le Z\le2X^{3/2}$ and $X\le Y\le2X$.
			For every half-open interval $I=[u,v)\subseteq[0,1)$, with length $|I|=v-u$, one has
			\begin{equation}\label{eq:reciprocal-unweighted}
				\sum_{X<p\le Y}\bigl(1_I(\{Z/p\})-|I|\bigr)
				\ll X^{5/6}(\log X)^{3}.
			\end{equation}
		\end{lemma}
		\begin{proof}
			For each $X\le t\le2X$ define
			\[
			D_{\Lambda,I}(t;Z)
			=\sum_{X<n\le t}\Lambda(n)\bigl(1_I(\{Z/n\})-|I|\bigr).
			\]
			For every integer $1\le k\le H$ and $H=[X^{1/6}]$, one obtains
			\[
			X\le kZ\le2X^{3/2}H\leq X^2.
			\]
			Thus Theorem~\ref{thm:classical} applies to all the frequencies $kZ$.
			Taking $w_n=\Lambda\left(n\right)$, $x_n=Z/n$, Lemmas~\ref{lem:ET} and \ref{lem:unweight}, followed by Theorem~\ref{thm:classical}, give
			\begin{align}
				|D_{\Lambda,I}(t;Z)|
				&\ll \frac{X}{H}+\sum_{k\le H}\frac{1}{k}\left|\sum_{X<n\leq t}\Lambda(n)e\left(\frac{kZ}{n}\right)\right|\notag\\
				&\ll \frac{X}{H}+\left(
				Z^{1/2}\sum_{k\le H}k^{-1/2}
				+X^{5/6}\sum_{k\le H}k^{-1}
				+X^{3/2}Z^{-1/2}\sum_{k\le H}k^{-3/2}\right)\log^3 X.\label{eq:app-fourier}
			\end{align}
			The resulting powers satisfy
			\[
			X/H\ll X^{5/6},\qquad
			Z^{1/2}H^{1/2}\ll X^{5/6},\qquad
			X^{3/2}Z^{-1/2}\le X^{3/4}.
			\]
			This gives
			\begin{align}
			\bigl|D_{\Lambda,I}(t;Z)\bigr|\ll X^{5/6}\log^4 X
			\qquad(X\le t\le2X)\label{eq: after using Theorem1.1}.
			\end{align}

			With
			$c_p=1_I(\{Z/p\})-|I|$, by Lemma~\ref{lem:unweight}, remove the higher prime powers 
			\begin{align*}
				\bigl|D_{\Lambda,I}(t;Z)\bigr|=  \left|\sum_{X<p\leq t}c_p \log p+\sum_{\substack{X<p^{k}\leq t\\k\geq 2}}c_p^{k} \log p\right|\ll \left|\sum_{X<p\leq t}c_p \log p\right|+X^{1/2}\log X.
			\end{align*}
			Lemma \ref{lem:unweight} and \eqref{eq: after using Theorem1.1} show that
			\begin{align*}
			 \left|\sum_{X<p\leq t}\left(1_I(\{Z/p\})-|I|\right)\right|\ll X^{5/6}\log^3 X.
			\end{align*}
			This finish the proof of Lemma \ref{lem:unweight}.
		\end{proof}
		
		\begin{proof}[Proof of Corollary~\textup{\ref{cor:application}}]
			Put $X=x^{2/3}$, thus
		\begin{align*}
		\mathcal A(x,h)
		=\#\{n\in\mathbb{N}:x<n\le x+h,\ X<P^+(n)\leq 2X\}.
		\end{align*}
			If $x<n\le x+h\le2x$ and a prime $p>X$ divides $n$, then
		\[
		\frac np<\frac{2x}{X}=2x^{1/3}<X<p
		\qquad(x>8).
		\]
		Thus $p=P^+(n)$ and no second distinct prime greater than $X$ divides $n$. Every integer counted by $\mathcal A(x,h)$ therefore contributes to exactly one term of the following sum:
		\begin{align*}
			\mathcal A(x,h)
			&=\sum_{X<p\le2X}\left(
			\left[\frac{x+h}{p}\right]
			-\left[\frac xp\right]\right).
		\end{align*}
			For real $Z\in[x,2x]=[X^{3/2},2X^{3/2}]$, define
			\[
			R(Z)=\sum_{X<p\le2X}\left(\left\{\frac Zp\right\}-\frac12\right).
			\]
			Thus we get
			\begin{align}
				\mathcal A(x,h)
				&=h\sum_{X<p\le2X}\frac1p+R(x)-R(x+h).\label{eq:app-floor}
			\end{align}
			For every $y\in[0,1)$, one has the identity
			\begin{equation}\label{eq:saw-integral}
				y-\frac12
				=-\int_0^1\bigl(1_{[0,u)}(y)-u\bigr)\dd u.
			\end{equation}
			Indeed, the integral of the indicator is 
			\begin{align*}
				\int_0^11_{[0,u)}(y)\dd u=1-y,
			\end{align*}
			its value at the single point $u=y$ does not alter the integral.
			Using the estimate \eqref{eq:reciprocal-unweighted}
			with $I=[0,u)$, $X=x^{2/3}$ and interchanging a finite sum with the integral, gives
			\begin{equation}\label{eq:app-saw}
				|R(Z)|=\left|\int_{0}^{1}\sum_{X<p\le 2X}\left(1_I\left(\left\{\frac{Z}{p}\right\}\right)-|I|\right)\dd u\right|\ll x^{5/9}\log^3 x\qquad(x\le Z\le2x).
			\end{equation}
			Equation~\eqref{eq:app-saw} proves \eqref{eq:application} uniformly for $0\le h\le x$.

			For the asymptotic, let $\pi(t)=\#\{p:p\le t\}$.
			The prime number theorem and partial summation (see \cite{IK}) give
			\begin{align}
				\sum_{X<p\le2X}\frac1p
				&=\frac{\pi(2X)}{2X}-\frac{\pi(X)}X+
				\int_X^{2X}\frac{\pi(t)}{t^2}\dd t\notag\\
				&=\frac{\log2}{\log X}+o\!\left(\frac1{\log X}\right)
				=\frac{3\log2}{2\log x}+o\!\left(\frac1{\log x}\right).\label{eq:app-pnt}
			\end{align}
			This together with \eqref{eq:app-saw}, give
			\begin{align}
				\mathcal A(x,h)
				&=h\left(\frac{3\log2}{2\log x}+o\!\left(\frac1{\log x}\right)\right)+x^{5/9}\log^3 x.
			\end{align}
			For every fixed $0<\varepsilon<4/9$ and $h\ge x^{5/9+\varepsilon}$,
			\[
			\frac{x^{5/9}\log^3 x}{h/\log x}
			\ll x^{-\varepsilon}(\log x)^{4}=o(1).
			\]
			Combining \eqref{eq:application} and \eqref{eq:app-pnt}
			proves \eqref{eq:application-asymptotic}, uniformly in the specified range of $h$.
			
			Thus, we finish the proof of the Corollary \ref{cor:application}.
		\end{proof}
		\subsection{Comparison with specialized short-interval results}\label{sec:application-literature}
		The counting function in Corollary~\ref{cor:application} has the exact representation
		\[
		\mathcal A(x,h)=\sum_{x^{2/3}<p\le2x^{2/3}}
		\sum_{x<pm\le x+h}1.
		\]
		
		\paragraph{Earlier reciprocal sawtooth estimates.}
		The asymptotic consequence \eqref{eq:application-asymptotic} follows from
		previous work, as the following deduction makes explicit.
		Define
		\begin{align*}
		\psi_0(t)=t-[t]-\frac12\qquad(t\in\R).
		\end{align*}
		Thus $\psi_0(t)=-1/2$ at integers.
		Liu--Wu--Yang~\cite[Proposition~4.1, (4.3)]{LWY} prove a reciprocal
		sawtooth estimate, and Ma--Wu~\cite[(2.5)--(2.6)]{MW} record its
		prime-prefix form. In the zero-shift case needed here, it states that
		for every fixed $\eta_0>0$,
		\begin{equation}\label{eq:prior-sawtooth}
			\sum_{D<p\le D'}(\log p)\psi_0(Z/p)
			\ll_{\eta_0}(Z^2D^7)^{1/12}Z^{\eta_0},
		\end{equation}
		uniformly for real parameters $	Z\ge3$, $Z^{6/13}\le D\le Z^{2/3}$ and $D<D'\leq 2D$.
		
		Take $X=x^{2/3}$, $Z\in[x,2x]$, and $D=X$.
		For sufficiently large $x$ the range conditions hold simultaneously, since
		\[
		\frac{(2x)^{6/13}}{x^{2/3}}=2^{6/13}x^{-8/39}\longrightarrow0,
		\qquad X\le Z^{2/3}.
		\]
		For $X\le t\le2X$, put
		\[
		F_Z(t)=\sum_{X<p\le t}(\log p)\psi_0(Z/p).
		\]
		Equation~\eqref{eq:prior-sawtooth} gives
		\[
		|F_Z(2X)|\ll_{\eta_0} Z^{1/6+\eta_0}X^{7/12}
		\ll_{\eta_0}x^{5/9+\eta_0}.
		\]
		This together with Lemma \ref{lem:unweight}, show that
			\begin{align}
				\sum_{X<p\le2X}\psi_0(Z/p)
				&\ll_{\eta_0}\frac{x^{5/9+\eta_0}}{\log x}\label{eq:prior-unweight}.
			\end{align}
	 That identity gives, uniformly for
		$0\le h\le x$,
		\begin{equation}\label{eq:prior-application}
			\mathcal A(x,h)
			=h\sum_{x^{2/3}<p\le2x^{2/3}}\frac1p
			+O_{\eta_0}\!\left(\frac{x^{5/9+\eta_0}}{\log x}\right).
		\end{equation}
		For fixed $0<\varepsilon<4/9$, take the fixed value
		$\eta_0=\varepsilon/2$. If $h\ge x^{5/9+\varepsilon}$, the error in
		\eqref{eq:prior-application} divided by $h/\log x$ is
		$O_{\varepsilon}(x^{-\varepsilon/2})=o(1)$.
		Together with \eqref{eq:app-pnt}, this recovers precisely
		\eqref{eq:application-asymptotic}, uniformly on its stated range,
		without using Theorem~\ref{thm:classical}.
		
		The explicit error in \eqref{eq:application} is derived here directly
		from Theorem~\ref{thm:classical}.
		 For every fixed $\eta_0>0$,
		\[
		\frac{x^{5/9+\eta_0}/\log x}
		{x^{5/9}(\log x)^{3}}
		\asymp\frac{x^{\eta_0}}{(\log x)^{4}}\longrightarrow\infty,
		\]
		and their implied constants depend on $\eta_0$.

	\bibliographystyle{amsplain}
	
    \end{document}